\documentclass[11pt,letterpaper,reqno]{amsart}
\usepackage[T1]{fontenc}
\usepackage{lmodern}
\usepackage[margin=1in]{geometry}
\usepackage{amssymb,mathtools,microtype}
\usepackage{xcolor}
\definecolor{inkblue}{HTML}{184D73}
\usepackage[unicode,colorlinks=true,allcolors=inkblue]{hyperref}
\hypersetup{pdftitle={Ruzsa--Szemer\'edi graphs at the quarter threshold},
  pdfauthor={Juntao Jin, Zhun Xiao, Xuting Li, Zihan Xiao},
  pdfkeywords={induced matchings, extremal graphs, entropy, hypercubes}}

\newtheorem{theorem}{Theorem}[section]
\newtheorem{lemma}[theorem]{Lemma}
\numberwithin{equation}{section}
\newcommand{\E}{\mathbb E}
\DeclareMathOperator{\Cov}{Cov}
\DeclareMathOperator{\Var}{Var}
\allowdisplaybreaks[1]
\AtBeginDocument{%
  \setlength{\abovedisplayskip}{6pt plus 2pt minus 2pt}%
  \setlength{\belowdisplayskip}{6pt plus 2pt minus 2pt}%
}
\title{Ruzsa--Szemer\'edi graphs at the quarter threshold}
\author{Juntao Jin}
\address[Juntao Jin]{Central South University, Changsha, China}
\email{7805240210@csu.edu.cn}
\author{Zhun Xiao}
\address[Zhun Xiao]{Wuhan University, Wuhan, China}
\email{2024302011049@whu.edu.cn}
\author{Xuting Li}
\address[Xuting Li]{Dundee International Institute of Central South University, Changsha, China; Faculty of Science Engineering and Business, University of Dundee, Dundee, United Kingdom}
\email{2665956@dundee.ac.uk}
\author{Zihan Xiao}
\address[Zihan Xiao]{Central South University, Changsha, China}
\email{0110250109@csu.edu.cn}
\thanks{Corresponding author: Juntao Jin (\texttt{7805240210@csu.edu.cn}).}
\subjclass[2020]{Primary 05C35, 05C70}
\keywords{Induced matching, Ruzsa--Szemer\'edi graph, entropy, hypercube}
\date{}

\begin{document}
\begin{abstract}
Suppose that the edges of a simple graph on $N$ vertices are partitioned
into $t$ induced matchings of $N/4$ edges each. We prove that
$t+\Var(\deg)/24\le 2\log_2 N+2$, where the variance is taken over a
uniformly random vertex. This establishes for every positive multiple of four
the bound suggested by Fox, Huang and Sudakov for large graphs.
The graphs attaining $t=2\log_2 N+2$ are precisely the antipodal
quotients of the cubes $Q_{2u+1}$, $u\ge1$. Each such graph
has a unique partition of this kind up to renaming the matchings.
The proof exposes incident colours in a random order in the bipartite
double cover. Counting edges at the first coordinate separating their
endpoints relates the degree variance to the entropy of the colour sets.
\end{abstract}
\maketitle

\section{Introduction}\label{sec:intro}

A matching in a finite simple graph is induced if its endpoints span
precisely the edges of the matching. Following \cite[p.~45]{FHS}, we call
$G$ an $(r,t)$-Ruzsa--Szemer\'edi graph if its edge set can be partitioned
into $t$ induced matchings of $r$ edges each. We regard the matchings as
colour classes and write $N$ for the total number of vertices of $G$.
How large can $t$ be for fixed $r$ and $N$? Throughout, $\log$ denotes
the logarithm to base two and $\ln$ the natural logarithm.

Ruzsa and Szemer\'edi~\cite{RS} showed that $r$ and $t$ cannot both
grow linearly with $N$. Alon, Moitra and Sudakov~\cite{AMS} constructed
graphs of edge density $1-o(1)$ with $r=N^{1-o(1)}$. We study the
threshold $r=N/4$ for matchings of linear size.

The endpoints of an edge $uv$ have only its colour in common. A second
common colour would give two edges of an induced matching joined by $uv$.
Hence their degrees sum to at most $t+1$. For $rt>0$, averaging over
the edges and applying Cauchy--Schwarz gives
\[
  t+1 \ge \frac{1}{rt}\sum_{uv\in E(G)}(\deg u+\deg v)
      = \frac{1}{rt}\sum_{v\in V(G)}(\deg v)^2
      \ge \frac{4rt}{N}.
\]
Thus $t$ is bounded in terms of $c$ alone when $r=cN$ with $c>1/4$
fixed. Fox, Huang and Sudakov gave a sharp upper bound on $r/N$ for
each $t$ \cite[Theorem~1.2]{FHS}. At $r=N/4$ the estimate above reduces to
$t+1\ge t$.

Fischer et al.~\cite{FLN} obtained $t=N^{\Omega(1/\log\log N)}$ for
$r=N/6-o(N)$. The construction of Goel, Kapralov and
Khanna~\cite{GKK} reaches fixed proportions arbitrarily close to one
quarter from below. In the formulation of Liu, Naidu, Nguyen and
Sundaresan~\cite[Proposition~2.2]{LNNS}, for each sufficiently small
fixed $\varepsilon>0$ and all sufficiently large $n$, there are bipartite
examples with $n$ vertices on each shore and
\[
 r=\lfloor(1/2-\varepsilon)n\rfloor,\qquad
 t\ge n^{c_\varepsilon/\log\log n}
\]
for some $c_\varepsilon>0$. Here $N=2n$, so $r/N$ tends to
$1/4-\varepsilon/2$.

At $r=N/4$, Theorem~1.3 of Fox, Huang and Sudakov
\cite[p.~46]{FHS} gives $t\le (6+o(1))\log N$ in general and
$t\le 2\log N+2$ for regular graphs, with equality in the latter bound
for infinitely many $N$. In their concluding remarks \cite[p.~55]{FHS}
they suggest that the regular bound should hold for all graphs when $N$
is sufficiently large. We prove this for every admissible $N$, with a
term measuring the variance of the degrees.

\begin{theorem}\label{thm:bound}
Let $N$ be a positive multiple of four and let $G$ be an
$(N/4,t)$-Ruzsa--Szemer\'edi graph on $N$ vertices. Then
\[
  t+\frac{V}{24}\le 2\log N+2,
  \qquad V=\frac1N\sum_{v\in V(G)}\bigl(\deg v-t/2\bigr)^2.
\]
\end{theorem}

The mean degree is $t/2$, so equality in $t\le 2\log N+2$ forces
regularity. To describe the graphs attaining equality, let $Q_d$ be the
cube on $\{0,1\}^d$ with adjacency at Hamming distance one. For $d\ge 2$
colour each edge by $(i,\epsilon)$, where $i$ is its direction and
$\epsilon$ is the $i$th bit of its even-weight endpoint. This colouring
of $Q_d$ \cite[Proposition~3.1]{FHS} occurs in Raskhodnikova's bipartite
construction \cite[Lemma~4.6, pp.~33--34]{Ras}. With $2^d$ strings on
each shore, take the component consisting of the even strings on the
left and the odd strings on the right.

For odd $d\ge 3$, complementing every bit exchanges the parity classes
and preserves each edge colour. Identify antipodal vertices and antipodal
edges to obtain a coloured graph on $2^{d-1}$ vertices. Choosing the
representatives with last bit zero gives $Q_{d-1}$ with two additional
matchings joining antipodes, one in each parity class. This is the
construction of Fox, Huang and Sudakov \cite[Corollary~3.2]{FHS}.

\begin{theorem}\label{thm:equality}
Under the hypotheses of Theorem~\ref{thm:bound}, equality
$t=2\log N+2$ holds if and only if $N=4^u$ for some integer $u\ge 1$
and $G$, with its given decomposition, is the coloured antipodal quotient
of $Q_{2u+1}$ described above, up to a graph isomorphism and a permutation
of the colours. On a fixed graph attaining equality, the partition into
these induced matchings is unique up to renaming the colours.
\end{theorem}

Fox, Huang and Sudakov~\cite[p.~55]{FHS} identify two losses in their
argument: they discard edges of low degree sum and then pass to a
subgraph of high minimum degree. We retain all edges by encoding degree
sums as Hamming distances. In the bipartite double cover we encode a
vertex on the left by the indicator string of its incident colours and
its copy on the right by the complementary string. For an edge
$e=uv$ the strings differ in $h_e=2+t-\deg u-\deg v$ positions, including
the colour of $e$. In the regular case $h_e=2$, so revealing the colours
in a uniformly random order separates the endpoints of each edge first
at its own colour with probability $1/2$. The matching condition
then bounds the expected number of edges counted in this way in terms of
the entropy of the string.

In general $h_e$ can vary, but $\sum_e(2-h_e)=2NV$ over the edges of the
cover. In Section~\ref{sec:separation} we assign charges so that the
expected charge to each edge is at least $1/2+a(2-h_e)$ for an absolute
constant $a>0$. The upper bound on the charges now contains a covariance
term arising from the imbalance between the two shores among vertices
with a common prefix. In Section~\ref{sec:covariance} we use the slack in
the entropy bound at each split to control this imbalance. At equality
every nonconstant split is balanced, which allows us to recover the cube
and its colours in Section~\ref{sec:equality}.

\section{Counting edges at their first separation}\label{sec:separation}

Let $G$ satisfy the hypotheses of Theorem~\ref{thm:bound}. If $t=0$,
then $V=0$ and the bound follows at once. Assume henceforth that $t>0$.

\subsection*{Colour sets and prefixes}

Take the bipartite double cover of $G$, with a left and a right copy of
each vertex. Each edge gives two edges across the shores, both of the
original colour. The subgraph induced by the endpoints of a colour is
the double cover of a matching, so each colour again forms an induced
matching~\cite[Lemma~3.3]{FHS}. Put $M=2N$ and $L=\log M$. The cover has
$Mt/4$ edges, and each colour meets half the vertices on each shore.

Write $b(v)\in\{0,1\}^t$ for the indicator of the colours incident with
$v$ on the left, and for the complement of this indicator on the right.
Let $Y(v)$ be $1$ on the left and $-1$ on the right. Define
\[
 X(v)=\deg v-t/2,\qquad W(v)=|b(v)|-t/2=Y(v)X(v),
\]
where $|b(v)|$ counts ones. At a uniformly chosen vertex we omit the
argument and write $X,Y,W$. Then $\E X=0$ and $\E W^2=\E X^2=V$.

For a cover edge $e=uv$ directed from left to right, the only colour
incident with both ends is its own. Indeed, any other common colour
would have $uv$ as an extra edge between its endpoints. Hence exactly
one bit changes from $1$ to $0$, namely the colour of $e$. The bits
changing from $0$ to $1$ correspond to colours missing at both ends.
The Hamming distance $h_e$ between the strings therefore satisfies
\[
 h_e=2+t-\deg u-\deg v,\qquad W(u)-W(v)=2-h_e.
\]
Counting each cover edge once gives
\begin{equation}\label{eq:edge-sum}
 \frac1M\sum_e (2-h_e)=\frac1M\sum_v (\deg v)^2-\frac{t^2}{4}=V.
\end{equation}

Expose the coordinates in a uniformly random order, independent of the
chosen vertex. Let $\mathcal F_k$ record the first $k$ indices in order
and the values of the corresponding bits. Given $\mathcal F_k$, the
vertex is uniform in the set of vertices with that prefix. We call this
set a node and write $m_k$ for its size. At this node put
\[
 p=\Pr(Y=1\mid\mathcal F_k),\qquad y_k=2p-1,
\]
and for each unexposed coordinate $i$ put
\[
 q_i=\E[b_i\mid\mathcal F_k],\qquad
 z_i=\tfrac12\Cov(Y,b_i\mid\mathcal F_k).
\]
For $k<t$ write $I$ for the next index at step $k+1$, suppressing the
dependence on $k$. It is uniform among the $s_k=t-k$ remaining indices.
Given the node and $I=i$, the vertex enters children of relative sizes
$q_i$ and $1-q_i$ with those probabilities. Thus the conditional mean of
$\log m_k-\log m_{k+1}$ is the binary entropy
$H(q_i)=-q_i\log q_i-(1-q_i)\log(1-q_i)$, with $0\log 0=0$. Summing gives
\begin{equation}\label{eq:entropy}
 \sum_{k=0}^{t-1}\E H(q_I)=L-R,\qquad R=\E\log m_t.
\end{equation}

On each shore every bit is fair. For two such bits the probabilities of
$00$ and $11$ coincide, as do those of $01$ and $10$. Thus complementing
both bits preserves their joint law. Since the strings on the two copies
of each vertex are complementary, any prefix of length at most
two has the same law on either shore. In particular $y_k=0$ for $k\le\min\{2,t\}$.

\subsection*{Charges at a split}

Call a separation successful if the first coordinate distinguishing the
ends of an edge is its own colour. Only successful separations receive
a charge. Charging one unit per success leaves a covariance term in the
count. We use this rule early, while many coordinates remain to control
that term. Later we charge the two endpoints separately so that the
covariance cancels on averaging over the next coordinate. This can reduce
the charge, but preserves the full unit whenever $h_e=2$.

More early steps improve the charge on edges with $h_e=1$ but leave
more covariance to bound. We choose $T=13t/32$ to balance these two
estimates. Independently of the order and the vertex, round $T$ to its floor
or ceiling with probabilities giving mean $T$. Take this many initial
steps to be early. The probability that step $k+1$ is early is
$\theta_k=\min\{1,(T-k)_+\}$, where $x_+=\max\{x,0\}$.

Fix a node and a next index $i$, and put $q=q_i$. The successful edges
at this split are precisely the edges of colour $i$ within the node.
Their left endpoints have bit $1$ and their right endpoints have bit $0$.
Since $\mathbf{1}_{Y=1}=(1+Y)/2$, the proportions of the whole node
available at the two ends are
\begin{align*}
 \Pr(Y=1,b_i=1\mid\mathcal F_k)&=pq+z_i,\\
 \Pr(Y=-1,b_i=0\mid\mathcal F_k)&=(1-p)(1-q)+z_i.
\end{align*}
Since these edges form a matching, the smaller proportion bounds the
early charge per vertex. Write
\[
 D(p,q)=\tfrac14 H(q)-\min\{pq,(1-p)(1-q)\},\qquad
 \beta(q)=\tfrac14 H(q)-q(1-q).
\]
The early bound is $H(q)/4-D(p,q)+z_i$. By Lemma~\ref{lem:scalar},
$D(p,q)\ge\beta(q)\ge0$, and $\beta(q)$ vanishes precisely at
$0,1/2,1$.

For a late split with $0<q<1$, define
\[
 \ell_1=-\tfrac14\log q,\quad \ell_0=-\tfrac14\log(1-q),\qquad
 \ell(u)=u\ell_1+(1-u)\ell_0.
\]
This affine function is tangent to $H(u)/4$ at $q$. By concavity and
the bound on $\beta$,
\[
 \ell(u)\ge H(u)/4\ge u(1-u)\qquad(0\le u\le1).
\]
Within the node, condition further on $W=w$, writing $p_w,q_w,z_{i,w}$
for $p,q_i,z_i$ under this conditioning. Let $\lambda_w$ be the point
nearest to $1-q_w$ in the interval
\[
 \bigl[\min\{1/2,\ell_1\},\ \max\{1/2,1-\ell_0\}\bigr].
\]
The interval is common to all layers $w$. Its length is
$(1/2-\ell_1)_++(1/2-\ell_0)_+\le1/2$, since $\ell_1,\ell_0\ge0$ and
$\ell_1+\ell_0\ge1/2$ by $q(1-q)\le1/4$. We have
\[
 \lambda_w q_w\le \ell(q_w),\qquad
 (1-\lambda_w)(1-q_w)\le \ell(q_w).
\]
Indeed, at $\lambda=1-q_w$ both products equal $q_w(1-q_w)$. Moving up
to the interval increases only the first, to at most $\ell_1q_w$. Moving
down increases only the second, to at most $\ell_0(1-q_w)$. Each bound
is a nonnegative summand of $\ell(q_w)$.

At a successful edge $uv$ charge $\lambda_{W(u)}$ to the left end and
$1-\lambda_{W(v)}$ to the right end. For $h_e=2$ the weights agree and
the charge is one. Even when the two ends lie in different layers the
charge is at least $1/2$ by the length of the interval. Counting available
endpoints separately in layer $w$ bounds the charge per vertex there by
\[
 \lambda_w(p_wq_w+z_{i,w})
 +(1-\lambda_w)\bigl((1-p_w)(1-q_w)+z_{i,w}\bigr)
 \le \ell(q_w)+z_{i,w}.
\]
Indeed, after subtracting $z_{i,w}$ the left side is a convex combination
of the two products above, with weights $p_w$ and $1-p_w$.
For fixed $i$, averaging the affine term over the layers gives
$\ell(q_i)=H(q_i)/4$. If $q_i$ is $0$ or $1$, there is no charge and
$H(q_i)$ and every $z_{i,w}$ vanish. Given the prefix, the choice of
$I$ is independent of the vertex and hence of its layer. We may therefore
average the covariance over all remaining indices within each layer.
The sum of the remaining bits in each layer is fixed, so $\sum_i z_{i,w}=0$. Thus the
mean late charge per vertex in the node is at most
$\E[H(q_I)\mid\mathcal F_k]/4$.

\subsection*{The total charge}

Consider one edge with $h=h_e$ differing bits. Given that the first
separation is early, or given that it is late, the first distinguishing
index is uniform among those $h$ bits whenever the conditioning event
has positive probability. Indeed, permuting these bits preserves each
event. Thus the conditional probability of success is $1/h$ in either
case.

The first separation is late precisely when all $h$ bits occur late.
If $K$ steps are late, this event has conditional probability
$\binom{K}{h}/\binom{t}{h}$. The sequence $\binom{K}{h}$, for $0\le K\le t$,
is linear for $h=1$ and has nonnegative second forward differences
$\binom{K}{h-2}$ for $h\ge2$. Its piecewise linear interpolation is
therefore convex. Since $K$ equals the floor or ceiling of its mean
$19t/32$, its expected binomial coefficient equals the interpolated
value there. By convexity this is at most $\E\binom{K'}{h}$ for
$K'\sim\operatorname{Bin}(t,19/32)$. Counting $h$-subsets of successes
gives $\E\binom{K'}{h}=\binom{t}{h}(19/32)^h$. The probability of late
separation is therefore at most $(19/32)^h$.

We seek an affine lower bound in $2-h$ so that we can sum it using
\eqref{eq:edge-sum}. For $h=1$ a success is certain and earns at least
one unit early and half a unit late. This suggests the slope
$a=T/(2t)=13/64$. We claim that the expected charge on the edge is at least
\[
 \tfrac12+a(2-h).
\]
For $h=2$ the charge has mean exactly $1/2$. In all cases the two rules
give a lower bound of $\bigl(1-(19/32)^h/2\bigr)/h$. This equals
$45/64$ for $h=1$ and $19/64+103/65536$ for $h=3$. For $h=4$ the
bound $1/(2h)=1/8$ already exceeds $3/32$, and for $h\ge5$ the claim
follows from nonnegativity.

Let $C$ be the total charge divided by $M$. Summing over edges and using
\eqref{eq:edge-sum} gives $\E C\ge t/8+aV$. To sum the node bounds at a
fixed step, weight each node by $m_k/M$, its probability under the
uniform choice of vertex for the given order. The rounding is independent
of all the splits. Thus, with $A_k=\E D(p,q_I)$, \eqref{eq:entropy} gives
\[
 \E C\le \frac{L-R}{4}-\sum_{k=0}^{t-1}\theta_k A_k
                +\sum_{k=0}^{t-1}\theta_k\E z_I.
\]
In each node the unexposed bits sum to $W$ plus a constant. Since
$YW=X$, averaging their covariances gives
\[
 \E[z_I\mid\mathcal F_k]
 =\frac{\Cov(Y,W\mid\mathcal F_k)}{2s_k}
 =\frac{\E[X\mid\mathcal F_k]-y_k\E[W\mid\mathcal F_k]}{2s_k}.
\]
Taking expectations leaves $-\E[y_k W]/(2s_k)$, which vanishes for
$k\le2$. Write
\[
 \Delta=t/2-L,\qquad S=R/4+\sum_{k=0}^{t-1}\theta_k A_k,\qquad
 J=\{k\in\mathbb Z:3\le k<T\}.
\]
Comparing the two estimates for $\E C$ yields
\begin{equation}\label{eq:charge}
 \frac{\Delta}{4}+aV+S\le Z,\qquad
 Z=-\frac12\sum_{k\in J}\frac{\theta_k}{s_k}\E[y_k W].
\end{equation}

\section{Bounding the covariance}\label{sec:covariance}

Since $\E W^2=V$, we can bound the terms $\E[y_k W]$ in
\eqref{eq:charge} by estimating $\E y_k^2$ and applying Cauchy--Schwarz.
If the unrevealed bits have large joint entropy, an imbalance between
the shores forces a large average deficit $D$ at the next split.
To deal with prefixes at which little entropy remains, we also bound the
loss in $\log m_k$ at earlier splits.

\subsection*{Two estimates for a single bit}

A fair split costs exactly one bit. We allow a loss of $11/10$ bits
before charging the excess to $\beta(q)$. The margin makes the excess
zero near $q=1/2$ and still leaves $t/2-(11/10)T>0$ at the last early split.

\begin{lemma}\label{lem:scalar}
Let $0\le p,q\le 1$. For a bit of mean $q$, let $U$ be the negative
logarithm of the probability of its observed value. Thus $U$ takes the
values $-\log q$ and $-\log(1-q)$ with probabilities $q$ and $1-q$,
omitting outcomes of probability zero. Then $D(p,q)\ge\beta(q)\ge0$,
with $\beta(q)=0$ precisely for $q\in\{0,1/2,1\}$, and
\begin{equation}\label{eq:scalar-bounds}
  D(p,q)\ge \frac{(2p-1)^2}{15}H(q),
  \qquad
  \E[(U-11/10)_+]\le 45\beta(q).
\end{equation}
\end{lemma}

\begin{proof}
Put $x=q-1/2$ and $v=4x^2$. The derivative of $1-H((1+u)/2)$ is
$\ln((1+u)/(1-u))/(2\ln 2)$. Integrating its power series from $0$ to
$2x$ for $|2x|<1$ gives
\[
  1-H(q)=\sum_{j\ge1}a_jv^j,
  \qquad a_j=\frac{1}{(\ln 2)\,2j(2j-1)}.
\]
By monotone convergence as $v\uparrow1$, the coefficients sum to one.
We use the bounds
\[
  \frac{9}{13}<\frac{842}{1215}<\ln 2
  =2\sum_{j\ge0}\frac{3^{-2j-1}}{2j+1}<\frac{25}{36}.
\]
The first three terms give the lower estimate. Replacing $2j+1$ by
$3$ for $j\ge1$ gives the upper estimate $2/3+1/36$.
Thus $c=1-a_1$ satisfies $5/18<c<7/25$.

Since $4\beta(q)=H(q)-1+v$, we have
\[
  4\beta(q)-cvH(q)=\sum_{j\ge1}(ca_j-a_{j+1})v^{j+1}.
\]
The ratios $a_{j+1}/a_j=(2j-1)(2j)/((2j+1)(2j+2))$ increase, starting
with $1/6$ and $2/5$. Hence the coefficient of $v^2$ is positive and
all subsequent coefficients are negative. The coefficients sum to
$c-(1-a_1)=0$, so replacing $v^{j+1}$ by $v^2$ in the negative terms
gives a lower bound of zero. Bounding the powers $v^j$ for $j\ge2$ by
$v^2$ in the entropy series gives $1-H(q)\le a_1v+cv^2$. We obtain
\begin{equation}\label{eq:beta-bounds}
  \beta(q)\ge \frac{c}{4}vH(q)\ge \frac{vH(q)}{15},
  \qquad
  \beta(q)\ge c(1-v)x^2.
\end{equation}
The second bound gives strict positivity for $0<v<1$, and the
definition gives zero at $v=0,1$.

For fixed $q$, the minimum of $D(p,q)$ over $p$ is $\beta(q)$, attained
at $p=1-q$. The difference $D(p,q)-(2p-1)^2H(q)/15$ is concave on each
of the intervals $[0,1-q]$ and $[1-q,1]$. At $p=0,1$ it equals
$(1/4-1/15)H(q)$, and at $p=1-q$ it is nonnegative by
\eqref{eq:beta-bounds}. This proves the first bound in
\eqref{eq:scalar-bounds}.

Write $b=\min(q,1-q)$, so $v=(1-2b)^2$. If $b\le1/5$, then
$3v\ge27/25$ and $\E[(U-11/10)_+]\le\E U=H(q)\le3vH(q)$.
For $b>0$ the outcome of probability $1-b$ has loss at most one, so
$\E[(U-11/10)_+]=b(-\log b-11/10)_+$. For $1/5\le b\le3/10$ this is
at most
\[
  b\log\frac{1}{2b}\le\frac{1}{2e\ln 2}<\frac9{32},
\]
since $-u\ln u$ is maximised at $u=1/e$, $e>1+1+1/2+1/6=8/3$
and $\ln2>2/3$.
Here $v\ge4/25$ and $H(q)\ge4b(1-b)\ge16/25$, so
$3vH(q)\ge192/625>9/32$. Both ranges are covered by
$3vH(q)\le45\beta(q)$.

For $3/10\le b\le1/2$ put $\tau=-\ln(2b)$. The inequality
$2\sinh(\tau/2)\ge\tau$ gives $b\tau^2\le(1-2b)^2/2=2x^2$.
Using $(u-1/10)_+\le(5/2)u^2$, which follows by completing the square,
we get
\[
  \E[(U-11/10)_+]
    =b\left(\frac{\tau}{\ln 2}-\frac1{10}\right)_+
    \le\frac{5b\tau^2}{2(\ln 2)^2}\le\frac{5x^2}{(\ln 2)^2}.
\]
Since $1-v\ge21/25$, we have
\[
  \frac{5}{(\ln 2)^2}<\frac{845}{81}<\frac{21}{2}
  =45\cdot\frac5{18}\cdot\frac{21}{25}\le45c(1-v).
\]
The second inequality in \eqref{eq:beta-bounds} now gives the claim.
\end{proof}

\subsection*{The imbalance at a prefix}

Suppose for now that $J$ is nonempty, so $t\ge8$. Put
\[
  d(x)=\frac t2-\frac{11x-1}{10},\qquad d_k=d(k).
\]
For $k\in J$ we have $d_k\ge d(T)=17t/320+1/10>0$. We claim that
\begin{equation}\label{eq:prefix-bias}
  d_k\E y_k^2\le 15s_k A_k+R+45\sum_{j<k} A_j+\Delta_+.
\end{equation}

Fix a node after $k$ reveals. Each completion of the prefix has
conditional probability equal to its multiplicity divided by $m_k$.
The multiplicity of the observed string is $m_t$, so the entropy of the
completion at this node is
\[
  \log m_k-\E[\log m_t\mid\mathcal F_k]
  \le \sum_{i\text{ remaining}} H(q_i).
\]
Indeed, reveal the remaining coordinates in any fixed order. The
expected log losses telescope to the left side, and concavity of $H$
bounds the expected loss at coordinate $i$ by $H(q_i)$.
Multiplying by $y_k^2=(2p-1)^2$ and applying Lemma~\ref{lem:scalar}
bounds the right side by $15\sum_i D(p,q_i)$. Averaging over the node,
using $y_k^2\le1$ for the multiplicity term and the uniform choice of
$I$ for the sum, gives
\begin{equation}\label{eq:prefix-upper}
  \E[y_k^2\log m_k]\le 15s_k A_k+R.
\end{equation}

For the reverse estimate, let $U_j=\log m_j-\log m_{j+1}$. Conditional
on $\mathcal F_j$ and the next index $I$, this has the distribution in
Lemma~\ref{lem:scalar} with $q=q_I$. Thus
$\E[(U_j-11/10)_+]\le45 A_j$. The first loss $U_0$ is exactly one since
every bit is initially fair. Along each path we have
\[
  \log m_k=L-\sum_{j<k} U_j
  \ge d_k-\Delta-\sum_{1\le j<k}(U_j-11/10)_+,
\]
since $1+(k-1)\cdot11/10=(11k-1)/10$. The losses and $y_k$ may be
dependent. As $0\le y_k^2\le 1$, multiplying by $y_k^2$ can only decrease
the nonnegative excesses, and $\Delta y_k^2\le\Delta_+$. Averaging gives
\[
  \E[y_k^2\log m_k]\ge d_k\E y_k^2-\Delta_+-45\sum_{j<k} A_j.
\]
Together with \eqref{eq:prefix-upper} this proves \eqref{eq:prefix-bias}.

\subsection*{Summing over the prefixes}

In a sum of \eqref{eq:prefix-bias} with weights $w_k$ supported on $J$,
the coefficient of $A_j$ is $15s_j w_j+45\sum_{k>j}w_k$. We want this
coefficient to be at most $\theta_j$, its coefficient in $S$. The ratio
$45/15=3$ suggests choosing a function $g$ with $g(T)=1$ and
$g'(x)=3g(x)/(t-x)$. Then the integral of $g'$ from $j$ to $T$ leaves
exactly $g(j)$ for the term at $j$.

Put $z=t-T=19t/32$ and $g(x)=z^3/(t-x)^3$ on $[0,T]$. For $k\in J$ take
\[
  w_k=\frac{\theta_k g(k)}{15s_k}
     =\frac{\theta_k z^3}{15s_k^4}
     =\frac{\theta_k g'(k)}{45},
\]
and take $w_k=0$ elsewhere. The intervals $[k,k+\theta_k]$ for $k\in J$
partition $[3,T]$. Since $g'$ is increasing,
$45\sum_k w_k\le g(T)-g(3)\le1$. If any $k>j$ has positive weight,
then $\theta_j=1$ and
\[
  45\sum_{k>j}w_k\le\int_j^T g'(x)\,dx=1-g(j),
  \qquad 15s_jw_j\le g(j).
\]
If all later weights vanish, either $w_j=0$ or
$15s_jw_j=\theta_jg(j)\le\theta_j$. Thus the coefficient bound holds
for every $0\le j<t$. As $\sum_k w_k\le1/45<1/4$, we obtain
\begin{equation}\label{eq:weighted-bias}
  \sum_{k\in J} w_k d_k\E y_k^2
  \le \sum_{j<t}\theta_j A_j+\frac{R+\Delta_+}{4}
  = S+\frac{\Delta_+}{4}.
\end{equation}

By Cauchy--Schwarz, $|\E[y_k W]|\le\sqrt{V\E y_k^2}$. Applying the
same inequality to the sum over $k$ in \eqref{eq:charge}, with
\eqref{eq:weighted-bias}, gives
\begin{equation}\label{eq:covariance-bound}
  |Z|\le\frac{\sqrt V}{2}\sum_{k\in J}\frac{\theta_k}{s_k}\sqrt{\E y_k^2}
  \le\frac12\sqrt{VB\bigl(S+\Delta_+/4\bigr)},
\end{equation}
where
\[
  B=\sum_{k\in J}\frac{\theta_k^2}{s_k^2 w_k d_k}
    =\frac{15}{z^3}\sum_{k\in J}\theta_k\frac{(t-k)^2}{d_k}.
\]

\subsection*{The integral estimate}

The arithmetic--geometric mean bound in \eqref{eq:covariance-bound}
will cost $BV/16$ in addition to $S+\Delta_+/4$. To leave $V/192$ of
the term $aV$ in \eqref{eq:charge}, it suffices to have
$B\le16(a-1/192)=19/6$. We show that $B<19/6$ for all $t\ge8$. On $[3,T]$ the function
$f(x)=(t-x)^2/d(x)$ has derivative
\[
  f'(x)=\frac{(t-x)(t/10+11x/10-1/5)}{d(x)^2}>0.
\]
Integrating over the same intervals as above gives
\[
  B\le\frac{15}{z^3}\int_3^T\frac{(t-x)^2}{d(x)}\,dx.
\]
Put $u=320d(x)=160t-352x+32$. The endpoints become $P=160t-1024$
and $Q=17t+32$, respectively. With $E=192t-32$ and $F=352z=209t$
we have $352(t-x)=u+E$, so
\begin{align*}
  B &\le \frac{4800}{F^3}\int_Q^P \frac{(u+E)^2}{u}\,du \\
    &= \frac{4800}{F^3}\left(\frac{P^2-Q^2}{2}+2E(P-Q)
                +E^2\ln\frac{P}{Q}\right).
\end{align*}
The tangent to $\ln v$ at $4$ gives
$\ln v\le\ln4-1+v/4<7/18+v/4$ by $\ln2<25/36$. Substitute this bound
with $v=P/Q$, subtract the resulting expression from $19/6$ and multiply
by $6QF^3>0$. It remains to prove positivity of
\[
  \begin{aligned}
    \Phi={}&19QF^3-800Q\bigl(18(P^2-Q^2)+72E(P-Q)\bigr)\\
            &{}-800E^2(14Q+9P).
  \end{aligned}
\]
Set $\xi=t-12$. Substitution of $P=896+160\xi$, $Q=236+17\xi$,
$E=2272+192\xi$ and $F=2508+209\xi$ yields
\[
  \begin{aligned}
    \Phi={}&2948773267\xi^4+64524467248\xi^3+271442747040\xi^2\\
           &{}-821477257472\xi+869219646208.
  \end{aligned}
\]
For $-4\le\xi\le0$, the cubic and quadratic terms together are at least
\[
  (271442747040-4\cdot64524467248)\xi^2=13344878048\xi^2,
\]
and the remaining terms have positive sum. For $\xi\ge0$, the quadratic,
linear and constant terms together exceed $210\cdot10^9(\xi-2)^2$, by
comparison of the three coefficients. This proves $B<19/6$.

\begin{proof}[Proof of Theorem~\ref{thm:bound}]
We need $\Delta\le -V/48$. If $J$ is empty, $Z=0$ and
\eqref{eq:charge} gives $\Delta\le-4aV\le -V/48$ since $S\ge0$.
Otherwise put $S_*=S+\Delta_+/4$. By \eqref{eq:covariance-bound} and the
arithmetic--geometric mean inequality,
\[
  Z\le 2\sqrt{S_*\cdot BV/16}\le S_*+\frac{BV}{16}\le S_*+\frac{19V}{96}.
\]
Substituting in \eqref{eq:charge} and using
$a-19/96=13/64-19/96=1/192$, we obtain
\[
  \frac{\Delta}{4}+\frac{V}{192}\le\frac{\Delta_+}{4}.
\]
If $\Delta<0$, this gives $\Delta\le -V/48$. If $\Delta\ge0$, it forces
$V=0$. Then $W=0$ almost surely, so $Z=0$ and \eqref{eq:charge} forces
$\Delta=0$. Thus $t+V/24\le 2L=2\log N+2$ in both cases.
\end{proof}

\section{Equality}\label{sec:equality}

\begin{proof}[Proof of Theorem~\ref{thm:equality}]
Suppose $t=2L$. By Theorem~\ref{thm:bound}, $V=0$. Every vertex in the
cover has degree $d=t/2=L$, every string has weight $d$, and $h_e=2$
for every edge. Repeat the count in Section~\ref{sec:separation} with
every step early. Each edge earns one unit with probability $1/2$, and
the sum of the remaining covariances in each node is zero since $W=0$.
Hence
\[
 \frac L4=\frac t8\le\frac{L-R}{4}-\sum_{k=0}^{t-1}A_k.
\]
By nonnegativity, $R=0$ and every $A_k=0$. The first assertion makes
all $M=2^d$ strings distinct. Every nonempty prefix and every allowable
next index have positive probability, so the second assertion gives
$D(p,q_i)=0$ for each such choice. By Lemma~\ref{lem:scalar}, every bit
conditional on any prefix is constant or fair.

For two distinct bits, condition one on the other. Its two conditional
means belong to $\{0,1/2,1\}$ and sum to one since both bits are fair.
Thus the two bits are independent, identical or complementary. Group
the bits into classes up to complementation, viewing each bit as a
function on the vertices. Fix $b_i$. Taking its covariance with the
constant $\sum_j b_j=d$ gives
\[
 0=\sum_j\Cov(b_i,b_j)
  =\tfrac14\bigl(\#\{j:b_j=b_i\}-\#\{j:b_j=1-b_i\}\bigr),
\]
since bits outside its class are independent of $b_i$. Each class has
at least two members, so there are at most $d$ classes.

To pass from pairwise independence to the joint distribution, choose
one representative in each class. Their values determine the entire
string. If there are $\ell$ classes, the $2^d$ distinct strings give
$2^d\le 2^\ell$, forcing $\ell=d$. Each class is therefore a complementary
pair and the representatives take every value in $\{0,1\}^d$ exactly
once. Complementary bits flip together, so the two bits that change
along an edge form one pair. Thus the cover is a spanning subgraph of $Q_d$.
It is simple and $d$-regular, hence is the whole cube.

By connectedness, the shores are the parity classes. If necessary,
replace one representative by its complement to make the left shore
even. On an edge in direction $i$ the colour is the unique bit in that
pair dropping from $1$ to $0$ from left to right. Naming the
representative $(i,1)$ and its complement $(i,0)$ gives exactly the
colouring in Section~\ref{sec:intro}. The involution exchanging the two
copies of each vertex complements every bit and thus acts by the
antipodal map. It interchanges the shores, so $d$ is odd. Since
$N=2^{d-1}\ge4$, we have $d=2u+1$ for some $u\ge1$. Taking the quotient
recovers $G$ together with its given colours, proving uniqueness up to
vertex and colour permutations.

Now fix the uncoloured graph $G$ and its double cover with its two
shores. Each extremal partition gives an isomorphism of this same cover
with $Q_d$, taking the left shore to the even vertices. We can recover
the partition without choosing such an isomorphism. Indeed, the directions
of a cube are precisely
the equivalence classes of edges under the relation generated
by opposite sides of a $4$-cycle. A $4$-cycle alternates between
two directions, and any two edges in the same direction are linked by
a sequence of squares obtained by changing the other coordinates one at
a time. Deleting all edges of a direction leaves two connected half-cubes.
Both the direction and this split are intrinsic to the cover. By the colour
rule just proved, two edges of that direction have the same colour
exactly when their left endpoints lie in the same half. This recovers
the colour classes in the cover from the underlying graph and its fixed
shores. Both lifts of each base edge have the same colour, so the
partition downstairs is determined as well.

Conversely, let $d\ge3$ be odd. In $Q_d$ each colour $(i,\epsilon)$
forms a matching of $2^{d-2}$ edges, one for each even vertex with
$i$th bit $\epsilon$. Its odd endpoints have the opposite bit, so no
edge of another direction joins its endpoints. This proves inducedness.
Complementation exchanges the two parities and preserves the colour,
since the complement of the odd endpoint has $i$th bit $\epsilon$.

The quotient has no loops since antipodes are at distance $d$. Distinct
neighbours of a fixed vertex are at distance two, so they belong to
distinct antipodal pairs. Thus each edge of the quotient lifts to exactly
two antipodal edges, with no multiple edges in the quotient. Every
vertex orbit incident with a given colour consists of two endpoints of
that colour, whose partners are antipodal. Hence the colour descends to
a matching, and any extra adjacency between its endpoints would lift to
one in the cube. The quotient has $N=2^{d-1}$ vertices and $2d$ induced
matchings of $2^{d-3}=N/4$ edges each. In the representatives with last
bit zero the last direction joins antipodes of $Q_{d-1}$, with its two
colours distinguished by parity, as in \cite[Corollary~3.2]{FHS}.
This gives $t=2\log N+2$. For $d=3$ the quotient is $K_4$ with six
single-edge colour classes.
\end{proof}

\subsection*{Larger matchings}
If $4\mid N$ and $r\ge N/4$, retaining any $N/4$ edges of each
matching preserves inducedness, so Theorem~\ref{thm:bound} still gives
$t\le 2\log N+2$. In fact, for $p=N/(4r)$ we have
\[
  t+\frac{p^2}{24}\Var(\deg_G)+\frac{(1-p)t}{48}\le 2\log N+2.
\]
Choose the retained subsets uniformly and independently across colours.
At a vertex of degree $k$ the retained degree has distribution
$\operatorname{Bin}(k,p)$, since at most one edge of each colour meets it.
The original mean degree is $2rt/N=t/(2p)$, and every sampled graph
has mean degree $t/2$. By the law of total variance, the expected
degree variance of the sampled graph is
$p^2\Var(\deg_G)+(1-p)t/2$. Averaging Theorem~\ref{thm:bound} now gives
the inequality.
In particular, $t=2\log N+2$ requires $r=N/4$.

\begin{samepage}
\subsection*{Further questions}
What is the largest coefficient that can replace $1/24$ in
Theorem~\ref{thm:bound}? For regular bipartite graphs, Fox, Huang and
Sudakov~\cite[p.~52]{FHS} proved $t\le 2\log N$ at $r=N/4$. Does this
bound hold for all bipartite graphs at the same threshold?

The Kneser graphs $KG(2k+1,k)$ have $t=2k+1\sim\log N$ and
$r-N/4=N/(4t)$, whereas the cubes have $t=2\log N$ and $r=N/4$.
Motivated by the interpolation question in \cite[pp.~55--56]{FHS},
we ask: for which fixed $c\in(1,2]$ are there families with
$t\sim c\log N$ and $r-N/4=\Omega(N/\log N)$?
\par\end{samepage}

\section*{Declaration of generative AI and AI-assisted technologies in the manuscript preparation process}

During the preparation of this work, the authors used AI-assisted research and writing tools (OpenAI Codex and Google Gemini) to assist with exploratory derivations, verification checks, literature verification, and improving the clarity and exposition of the text. After using these tools, the authors thoroughly reviewed, verified, and edited all mathematical arguments and text and take full responsibility for the content of the published article.

\bibliographystyle{amsplain}
\bibliography{references}
\end{document}